\documentclass[10pt]{amsart}

\usepackage{appendix}
\usepackage{graphicx}
\usepackage{amsmath}
\usepackage{amssymb}
\usepackage{amsfonts}
\usepackage{mathrsfs}
\usepackage{enumerate}
\usepackage{lipsum}
\usepackage{nomencl}
\usepackage{tikz-cd}
\usepackage[UKenglish]{babel}
\usepackage{bm}
\usepackage{hyperref}
\hypersetup{
colorlinks=true, 
linkcolor=cyan, 
urlcolor=magenta, 
citecolor=blue 
}

\usepackage{amsthm}
\newtheoremstyle{my_theorem_style}
{}
{}
{\it}
{}
{\bfseries}
{.}
{ }
{}
\theoremstyle{my_theorem_style}
\newtheorem{definition}{Definition}[section]
\newtheorem{proposition}[definition]{Proposition}
\newtheorem{theorem}[definition]{Theorem}
\newtheorem{lemma}[definition]{Lemma}
\newtheorem{corollary}[definition]{Corollary}

\renewenvironment{proof}{\noindent {\textbf{Proof.}}}{\\\textbf{Q.E.D.}}

\DeclareMathOperator{\Alb}{Alb}

\newcommand{\abcanhtpairing}[2]{\langle #1, #2 \rangle_{A, D}}

\newcommand{\an}{\textrm{an}}

\newcommand{\C}{\mathbb{C}}

\DeclareMathOperator{\Cl}{Cl}

\newcommand{\eps}{\varepsilon}
\DeclareMathOperator{\Ext}{Ext}

\newcommand{\G}{\mathbb{G}}

\DeclareMathOperator{\Hom}{Hom}

\DeclareMathOperator{\Lie}{Lie}

\DeclareMathOperator{\NS}{NS}

\newcommand{\openlocus}{\circ}

\renewcommand{\P}{\mathbb{P}}
\renewcommand{\phi}{\varphi}
\DeclareMathOperator{\Pic}{Pic}

\newcommand{\Q}{\mathbb{Q}}

\newcommand{\R}{\mathbb{R}}
\renewcommand{\rho}{\varrho}

\DeclareMathOperator{\Spec}{Spec}

\usepackage[OT2,T1]{fontenc}
\DeclareSymbolFont{cyrletters}{OT2}{wncyr}{m}{n}
\DeclareMathSymbol{\Sha}{\mathalpha}{cyrletters}{"58}

\renewcommand{\vec}[1]{\bm{#1}}

\newcommand{\Z}{\mathbb{Z}}
\DeclareMathOperator{\zariskiClosure}{Zcl}

\begin{document}

\begin{abstract}
    We provide effective upper bounds for the height and degree of points lying in the intersection of a curve with the division hull of a finitely generated subgroup of a semi-abelian variety. The dependence on the rank of the subgroup and on the heights of its generators is explicit. This implies some effective cases of Siegel's theorem for affine curves with at least two points at infinity. The proofs do not make use of diophantine approximation or linear forms in logarithms.
\end{abstract}

\title{On effectivity in the semi-abelian Mordell--Lang conjecture}
\author{Joseph Harrison}
\maketitle

\section{Introduction}

In 1922, Mordell \cite{Mordell_on_the_rational_solutions_on_the_indeterminate_equations_of_the_third_and_fourth_degrees} proved that the group of rational points on an elliptic curve is finitely generated, and conjectured that the set of rational points on a curve of genus at least $2$ is finite, a statement which later became known as the Mordell conjecture. It was soon observed that this conjecture points to a more general principle. Indeed, if $C$ is regarded as a subvariety of its Jacobian variety $J$, then $C(\Q) = C(\overline{\Q}) \cap J(\Q)$ and $J(\Q)$ is known to be a finitely generated abelian group by Weil's extension \cite{Weil_the_arithmetic_of_algebraic_curves} of Mordell's 1922 result. Prompted by this, Lang \cite{Lang_integral_points_on_curves} formulated the following generalisation of the Mordell conjecture, where we have written $\zariskiClosure_Y(S)$ for the Zariski closure of a subset $S$ of a variety $Y$.

\begin{theorem}[Mordell conjecture after Lang]
\label{Faltings--Vojta}
    Let $G$ be a semi-abelian variety defined over an algebraically closed field $k$ of characteristic zero. Let $X$ be a closed subvariety of $G$ and let $\Gamma$ be a finitely generated subgroup of $G(k)$. Then there exist $g_1, \dots, g_s \in \Gamma$ and $H_1, \dots, H_s$ connected algebraic subgroups of $G$ such that
    \begin{align*}
        \zariskiClosure_G(X \cap \Gamma) = \bigcup_{i = 1}^s (g_i + H_i).
    \end{align*}
\end{theorem}

For abelian varieties, this conjecture was proved by Faltings \cite{Faltings_the_general_case_of_S._Langs_conjecture}, who earlier \cite{Faltings_finiteness_theorems_for_abelian_varieties_over_number_fields} had succeeded in proving Mordell's conjecture via a quite different method involving Galois representations. Finally, it was Vojta \cite{Vojta_integral_points_on_subvarieties_of_semiabelian_varieties_I} who settled the semi-abelian case. Strictly speaking, the proofs of Faltings and Vojta deal with the case when $k$ is the field of algebraic numbers, but the general case follows from specialisation arguments. For this see Mazur's article \cite[Section 7]{Mazur_abelian_varieties_and_the_Mordell--Lang_conjecture} or the general approach of Barroero and Dill \cite{Barroero--Dill_distinguished_categories_and_the_Zilber--Pink_conjecture}. 

When $k$ is the field of algebraic numbers and $G(k)$ is equipped with a suitable height function, we may ask for an effective bound on the heights of the points $g_i$ and the degrees of the subgroups $H_i$. The latter problem can be resolved effectively: one may compile a list of finitely many relevant algebraic subgroups using a geometric method of Bombieri and Zannier \cite[Lemma 2]{Bombieri--Zannier_heights_of_algebraic_points_on_subvarieties_of_abelian_varieties}, and then determine the Zariski closure of $\Gamma$ in each of those algebraic subgroups using Masser's relation group bounds \cite{Masser_linear_relations_on_algebraic_groups}.

The finiteness of the number of translates in Theorem \ref{Faltings--Vojta} follows the method of Thue, Siegel, Dyson and Roth in diophantine approximation, and thus inherits a certain ineffectivity which prevents a solution to the former problem. In some situations, one may apply Baker's method on linear forms in logarithms (see, for example, Baker's book \cite{Baker_transcendental_number_theory}) to determine the Zariski closure of $X(k) \cap \Gamma$. In these applications, $\Gamma$ is typically a group of integral points (see Section \ref{introduction/diophantine_applications} below), and one searches for an effective height bound that depends not on generators of $\Gamma$, but on arithmetic invariants of the base field, such as regulators and class numbers. There is also the $p$-adic method of Chabauty and Skolem \cite{Chabauty_on_the_rational_points_on_algebraic_curves_of_genus_at_least_one, Stroeker--Tzanakis_on_the_application_of_Skolems_p-adic_method}, made effective by Coleman \cite{Coleman_effective_Chabauty} and developed by many other authors, which involves restrictions on the rank of $\Gamma$.

By imposing conditions on $\Gamma$ and $X$, we obtain some effective results related to Theorem \ref{Faltings--Vojta}, where the bounds are allowed to depend on the generators of $\Gamma$. The height function $h_G$ appears in many works in the diophantine geometry of semi-abelian varieties and depends on a choice of ample, symmetric divisor $D$ on $A$. The pairing $\langle \, \cdot \, , \cdot \, \rangle_D$ is then the canonical height pairing associated to $D$. Both are defined in Section \ref{preliminaries/heights} below. For a vector $\vec{n}$ we write $|\vec{n}|_2$ for the $L^2$-norm.

\begin{theorem}
\label{introduction_Mordell_height_bound}
    Let $G$ be a semi-abelian variety defined over a number field $k$, which is an extension of an abelian variety $A$ by the algebraic torus $\G_m^t$. Let $X$ be a smooth, irreducible closed subvariety of $G$ of dimension $1$ having finite N{\' e}ron--Severi group. Let $x_1, \dots, x_r \in G(k)$ such that $\pi(x_1), \dots, \pi(x_r)$ are linearly independent, where $\pi$ denotes the abelian quotient morphism $G \to A$. Then every $\vec{n} \in \Z^r$ with $y + n_1 x_1 + \dots + n_r x_r \in X(\overline{k})$ for some torsion point $y \in G(\overline{k})$ satisfies either
    \begin{align*}
        |\vec{n}|_2 \leq c_1
        R^{-1} \left(H^{2r - 1}\max\{1, H\}\right)^{1/2}
    \end{align*}
    or $h_G(n_1 x_1 + \dots + n_r x_r) < 1$, where $c_1$ is an effectively computable constant depending only on $G$ and $X$, and
    \begin{align*}
        R(x_1, \dots, x_r) &= 
        \det\langle \pi(x_i), \pi(x_j)\rangle_D
        \max\{1, r - 1\}^{r - 1}, \\
        H(x_1, \dots, x_r) &=
        \sum_{i = 1}^r h_G(x_i).
    \end{align*}
\end{theorem}

The hypothesis that the N{\' e}ron--Severi group $\NS(X)$ is finite is equivalent to asking that $X$ is not projective, and it is satisfied if and only if $\NS(X)$ is trivial. Thus the theorem does not apply to any case of Theorem \ref{Faltings--Vojta} where $G$ is an abelian variety. It is possible to apply the theorem to a translate of an algebraic subgroup of $\G_m^t$, but the hypothesis on $\pi(x_1), \dots, \pi(x_r)$ make the statement trivial in this case.

The upper bound on $|\vec{n}|_2$ leads (see Lemma \ref{height_upper_bounds}) to the height upper bound
\begin{align*}
    h_G(x) \leq \max\left\{1, c_1^2 R^{-2} H^{2r} \max\{1, H\}\right\}
\end{align*}
for $x \in X(k) \cap \Gamma$. However the bound on $|\vec{n}|_2$ can only be recovered from the upper bound on $h_G(x)$ up to a factor of $R^{-1}H^{r - 1}$ (see Lemma \ref{height_growth}), and is likely to be more useful in some applications where not all points of bounded height are expected to lie on $\Gamma$, or where one wishes to use lattice reduction methods to further narrow the search space

The constant $c_1$ takes the form $4\max\{c_6, \deg(X)^2\}$, where $c_6$ is an effectively computable constant depending on $G$ and $X$, and $\deg(X)$ is the degree of $X$ computed with respect to a particular choice of ample line bundle, as explained in Section \ref{preliminaries} below. We do not have an explicit expression for $c_6$, however it originates from an application of the Weil height machine in Lemma \ref{quasi-equivalence_of_heights}, and so one can compute it, at least in principle, once a quasi-projective embedding of $G$ has been chosen. 

The condition that $\pi(x_1), \dots, \pi(x_r)$ are linearly independent on $A$ is a very general condition on the generators, in the sense that tuples $(x_1, \dots, x_r)$ that fail such a condition are contained in a countable union of proper closed subvarieties of $G$. In fact, this requirement may essentially be removed since $R$ vanishes if it is not satisfied. Although $R$ is easily computable from $x_1, \dots, x_r$, we prove in Section \ref{finitely_generated_groups} the following bound which depends only on $A$, $d$ and the rank $r$. The bound is obtained by combining the method of Autissier, Hindry and Pazuki \cite{regulator_lower_bounds} with the recent explicit result of Gaudron and R{\' e}mond \cite{small_points_on_an_abelian_variety} regarding the number of small points on abelian varieties. 

\begin{proposition}[Regulator lower bound]
\label{introduction_regulator_lower_bound}
    Let $A$ be an abelian variety defined over a number field $k$ of degree $d$ over $\Q$. Let $x_1, \dots, x_r$ be linearly independent points in $A(k)$. Then
    \begin{align*}
        \left(\det\langle x_i, x_j \rangle\right)^{-1}
        \leq
        3 (256dgr)^r c_2^2 d^{2g}
        \max\{1, h_F(A), \log h^0(A, D), \log d\}^{2g}, 
    \end{align*}
    where $c_2 = 9880$ if $g = 1$ and $c_2 = (200g)^{2g^2}$ if $g > 1$.
\end{proposition}

The presence of the term $\max\{1, r - 1\}^{r - 1}$ in the definition ensures that $R$ is in fact only exponential in $r$. The bound in Theorem \ref{introduction_Mordell_height_bound} is then roughly of the shape $|\vec{n}|_2 \ll_{G, k, X} \left((c H)^{2r - 1}\max\{1, H\}\right)^{1/2}$, where $c$ depends on $G$ and $k$ only.

\subsection{Mordell--Lang}

Lang \cite{Lang_division_points_on_curves} conjectured that Theorem \ref{Faltings--Vojta} should remain true if the finitely generated group $\Gamma$ is replaced with a group of finite rank, and this statement became known as the Mordell--Lang conjecture. He noted that his conjecture would specialise to the Manin--Mumford conjecture upon taking $\Gamma$ equal to the torsion subgroup of $G(k)$.

\begin{theorem}[Mordell--Lang conjecture]
\label{Faltings--McQuillan}
    Let $G$ be a semi-abelian variety defined over an algebraically closed field $k$ of characteristic zero. Let $X$ be a closed subvariety of $G$ and let $\Gamma$ be a subgroup of $G(k)$ of finite rank. Then there exist $g_1, \dots, g_s \in \Gamma$ and $H_1, \dots, H_s$ connected algebraic subgroups of $G$ such that
    \begin{align*}
        \zariskiClosure_G(X \cap \Gamma) = \bigcup_{i = 1}^s (g_i + H_i).
    \end{align*}
\end{theorem}

The Manin--Mumford conjecture was proved by Raynaud \cite{Raynaud_curves_on_an_abelian_variety_and_torsion_points, Raynaud_subvarieties_of_abelian_varieties_and_torsion_points} for abelian varieties and Hindry \cite{Hindry_around_a_conjecture_of_Serge_Lang} for semi-abelian varieties. The Mordell--Lang conjecture was proved by Faltings \cite{Faltings_the_general_case_of_S._Langs_conjecture} in the case of an abelian variety, and McQuillan \cite{McQuillan_division_points_on_semi-abelian_varieties} in the case of a semi-abelian variety.

As a first reduction, it suffices to prove the Mordell--Lang conjecture when $\Gamma$ is replaced with its division hull
\begin{align*}
    \Gamma^\mathrm{div} = \{g \in \Gamma : \exists N \in \Z_{\geq 1}, Nx \in \Gamma\},
\end{align*}
which has rank $r$ and is the smallest divisible subgroup of $G(\overline{k})$ containing $\Gamma$. In fact, we may assume that $\Gamma$ is a finitely generated, free subgroup of rank $r$ in $G(k)$ and study the Zariski closure of $X(\overline{k}) \cap \Gamma^\mathrm{div}$. The main difficulty in proving Theorem \ref{Faltings--McQuillan}, lies in showing that points of $x \in X(\overline{k}) \cap \Gamma^\mathrm{div}$ have bounded degree, or better that there is a bound on the smallest positive integer $N$ such that $N x \in \Gamma$. This means that $X(\overline{k}) \cap \Gamma^\mathrm{div}$ lies in the subgroup of $\Gamma^{\mathrm{div}}$ generated by $[N]^{-1} \Gamma$ as $N$ runs over a finite set of integers, which reduces matters to the result of Faltings and Vojta (Theorem \ref{Faltings--Vojta}). Under the same hypotheses as Theorem \ref{introduction_Mordell_height_bound} we obtain bounds in the Mordell--Lang conjecture.

\begin{theorem}
\label{introduction_Mordell--Lang_bound}
    Let $G$, $x_1, \dots, x_r$ and $X$ be as in Theorem \ref{introduction_Mordell_height_bound}, and let $\Gamma$ denote the free subgroup of $G(k)$ generated by $x_1, \dots, x_r$. If $x \in X(\overline{k}) \cap \Gamma^\mathrm{div}$ and $N$ denotes the smallest positive integer with $N x \in \Gamma$ then
    \begin{align*}
        N &\leq c_3 \max\left\{1, R^{-1} \left(H^{2r - 1} \max\{1, H\}\right)^{1/2}\right\}, \\
        [k(x) : k] &\leq N^{2g + t}, \\
        h_G(x) &\leq
        c_4\max\{1, R^{-2} H^{2r - 1} \max\{1, H\}^2\}^2,
    \end{align*}
    where $c_3$ and $c_4$ are effectively computable constants depending only on $G$ and $X$, and the constants $R$ and $H$ are as in Theorem \ref{introduction_Mordell_height_bound}.
\end{theorem}

\subsection{Diophantine applications}
\label{introduction/diophantine_applications}

Theorem \ref{introduction_Mordell_height_bound} can be applied to the problem of determining the set of integral points on punctured curves. Indeed, let $X$ be a smooth, projective curve defined over a number field $k$ and let $\mathscr{X}$ be a flat, proper scheme over $S = \Spec(O_k)$ with generic fibre $X$. Let $U$ be the complement of two points in $X$, let $\mathscr{U}$ denote its Zariski closure in $\mathscr{X}$, so that the set of $O_k$-integral points on $U$ can be identified with $\mathscr{U}(S) \cap U(k)$.

We will use the notion of generalised Jacobians developed in Serre's book \cite{Serre_algebraic_groups_and_class_fields}. Recall that $U$ admits a generalised Jacobian variety $G$, which is an extension
\begin{align*}
    0 \to \G_m \to G \to J \to 0
\end{align*}
of the Jacobian variety $J$ of $X$. We may then choose a flat proper $S$-group scheme $\mathscr{G} \to S$ such that $G$ is isomorphic to the generic fibre of $\mathscr{G}$. We will assume that a $k$-rational point on $U$ giving an embedding $U \to G$ extends to a section $S \to \mathscr{U}$, and that the $S$-morphism $\mathscr{U} \to \mathscr{G}$ commutes with the embedding $U \to G$ on the generic fibres. This is satisfied if one starts with an embedding of $\mathscr{G}$ in $\P^n_S$, as described, for example in Hindry's article \cite{Hindry_commutative_algebraic_groups_explicit_examples}, and then defines the curve $X$ via equations in $\P^n_S$.

If $\Gamma$ denotes the intersection of the finitely generated group $\mathscr{G}(S)$ with $G$, then
\begin{align*}
    \mathscr{U}(S) \cap G(k) = U(k) \cap \Gamma
\end{align*}
and we have the exact sequence
\begin{align*}
    0 \to O_k^\times \to \Gamma \to J(k) \to \Pic(S).
\end{align*}
In particular, $\Gamma$ is finitely generated by a combination of the Mordell--Weil theorem and Dirichlet's unit theorem.

\begin{corollary}[Integral points on twice punctured curves]
\label{integral_points_on_curves}
    Suppose that $k$ is either the field of rational numbers or an imaginary quadratic field and that there is an $S$-morphism $\mathscr{U} \to \mathscr{G}$ that commutes with the embedding $U \to G$. Then the set of $O_k$-integral points on $U$ with respect to the model $\mathscr{X}$ is finite and effectively computable given generators of $J(k)$.
\end{corollary}
\begin{proof}
    The assumption on $k$ ensures that $O_k^\times$ is finite so $\Gamma$ projects to a finite index subgroup of $J(k)$. Then the hypotheses of Theorem \ref{Mordell_height_bound} are satisfied for the intersection of $U(k)$ with $\Gamma$.
\end{proof}

We point out that the assumptions on $k$ make the corollary trivial for $g = 0$. The finiteness statement is a special case of Siegel's celebrated theorem about integral points on curves. When $g \geq 1$, that theorem asserts the finiteness of sets of integral points on curves with only a single puncture. These affine curves still admit generalised Jacobian varieties, but they are extensions by the additive group $\G_a$, and we have not been able to extend our method to this case due to the lack of canonical height, as discussed below. Let us also mention that generators of $J(k)$ may be determined in many cases by the method of descent. It is not yet known that the descent algorithm always terminates, but this would follow from the finiteness of the $p$-part of the Tate--Shafarevich group of $J$, and so, in particular, from the strong form of the conjecture of Birch and Swinnerton-Dyer.

Once an upper bound is obtained via Theorem \ref{introduction_Mordell_height_bound}, it can be considerably improved using a method involving elliptic logarithms and lattice reduction. For this see Smart's book \cite[VI.3, XIII]{Smart_the_algorithmic_resolution_of_diophantine_equations}. Let us just say that if one has a bound $|\vec{n}|_2 \leq B$, then the method may be used to obtain a bound for the canonical height of order roughly $(\log B)^{1/2}$.

\subsection{Outline of the article}

Throughout the article, we have decided to work with a subvariety $X$ which is not necessarily a curve, in spite of the hypotheses in our results. Indeed, the only assumption we make on $X$ is that its N{\' e}ron--Severi group $\NS(X)$ (recalled in Section \ref{preliminaries/intersection_theory}) is finite, however we show in Proposition \ref{finite_NS_implies_curve} we show it is unlikely that this weaker assumption can be used to deduce any additional results. We still retain the general setup out of a belief that the argument can be extended to the case when the rank of $\NS(X)$ is strictly smaller than the rank of $\NS(A)$, which seems to be the limit of the method.

In Section \ref{preliminaries} we recall facts about intersection theory, semi-abelian varieties and heights that will be used later.

In Section \ref{finitely_generated_groups} we prove Theorem \ref{introduction_Mordell_height_bound}. Let us briefly sketch the idea of the proof. From the abelian part of the semi-abelian variety, one has the canonical height $h_{D}$ satisfying $h_{D}(Nx) = N^2 h_{D}(x)$. To a certain compactification of $G$ one can associate heights $h_{i, \zeta}(x)$ indexed by $i \in \{1, \dots, t\}$ and $\zeta \in \{0, \infty\}$, which can be regarded as measuring the distance from $x$ to the boundary of the compactification, each satisfying $h_{i, \zeta}(Nx) = |N|h_{i, \zeta}(x)$. The assumption that $\NS(X)$ is finite ensures the existence of $a_1, \dots, a_t, b \in \Z$ such that the approximate height relation
\begin{align*}
    |a_1 h_1(x) + \dots + a_t h_t(x) + bh_D(x)| \ll_{G, X} 1 + h_G(x)^{1/2}
\end{align*}
is satisfied for all $x \in X(\overline{k})$, where $h_G$ is the ample height appearing in Theorem \ref{introduction_Mordell_height_bound}. If $x = n_1 x_1 + \dots + n_r x_r$ for $\vec{n} \in \Z^r$ then this inequality is incompatible with the behaviour of the height functions under multiplication by $N$, which provides an upper bound for $|\vec{n}|_2$. As already mentioned, we do not think it necessary to assume $\NS(X)$ is finite. Indeed, if $D_1, \dots, D_k$ are ample divisors on $A$ and $k$ is larger than the rank of $\NS(X)$, then we may write down approximate height relations as before. However, we must now contend with a new enemy: ensuring that cancellations in the sum 
\begin{align*}
    \left|b_1 h_{D_1}(x) + \dots + b_k h_{D_k}(x)\right|,
\end{align*}
do not prevent us from showing that this quantity grows faster than $|\vec{n}|_2$. One approach would involve choosing the $b_1, \dots, b_k$ to ensure $b_1 D_1 + \dots + b_k D_k$ is ample. This can be done using the Nakai--Moishezon criterion, but only after introducing $k$ new inequalities that prevent an application of Siegel's lemma already used in the proof of Theorem \ref{introduction_Mordell_height_bound}. 

The argument involving approximate height relations may be used in the setting of arithmetic dynamics to prove cases of the dynamical Mordell--Lang conjecture. For instance, if $\P(E) \to X$ is a projective bundle and $f : \P(E) \to \P(E)$ is a morphism inducing $g : X \to X$ on the base, both morphisms finite, then one may determine the intersection of an orbit of $f$ with a curve as long as the degrees of $f$ and $g$ are quite different. We do not pursue this further here.

The existence of the heights $h_{i, \zeta}$ essentially uses the existence of the canonical height on $\G_m$, and thus we do not see a way to extend it to apply to extensions by powers of $\G_a$. Although the Mordell conjecture is false if $G$ contains a copy of $\G_a^2$, as exemplified by the integral points on a rational plane curve, we point out that the Mordell--Lang conjecture for extensions of elliptic curves by $\G_a$ is known to hold \cite{Ghioca--Hu--Scanlon--Zannier_a_variant_of_the_Mordell--Lang_conjecture}. The proof in \textit{loc. cit.} invokes Siegel's theorem about integral points on elliptic curves with one puncture, and therefore cannot be reasonably adjusted to prove effective versions of that theorem.

In Section \ref{finite_rank_groups} we prove Theorem \ref{introduction_Mordell--Lang_bound}, which extends Theorem \ref{introduction_Mordell_height_bound} to groups of finite rank. The proof follows the---by now well-trodden---path of the Pila--Zannier method. In Section \ref{finite_rank_groups/definability} we state the definability results that we need, and in Section \ref{finite_rank_groups/large_Galois_orbits} we give a lower bound for the cardinality of certain Galois orbits. These two ingredients are combined to finish the proof of Theorem \ref{introduction_Mordell--Lang_bound} in Section \ref{finite_rank_groups/proof_of_height_bound}.

\subsection{Artificial intelligence disclosure}

Artificial intelligence tools where not used in the production of this work.

\subsection{Acknowledgements}

We thank for Harry Schmidt for many helpful and encouraging conversations regarding this work. Joseph Harrison is supported by the Warwick Mathematics Institute Centre for Doctoral
Training, and gratefully acknowledges the funding from the UK Engineering and Physical
Sciences Research Council (Grant number: \texttt{EP/W524645/1}).
\section{Preliminaries}
\label{preliminaries}

\subsection{Intersection theory}
\label{preliminaries/intersection_theory}

We fix notation regarding intersection theory. One can consult Fulton's book \cite{Fulton_intersection_theory} and Lazarsfeld's book \cite{Lazarsfeld_positivity_in_algebraic_geometry_I} for more details. The term variety shall always refer to a reduced, separated scheme of finite type over the field $k$. Let $X$ be an irreducible variety. We write $A^l(X)$ for the Chow group of codimension $l$ cycles on $X$ up to rational equivalence. Then $A^1(X)$ is the divisor class group $\Cl(X)$ \cite[II.6]{hartshorne1977}. When $X$ is smooth, one has a bilinear intersection pairing $A^l(X) \times A^m(X) \to A^r(X)$, $r = \min\{l + m, \dim(X)\}$, denoted $(\alpha \cdot \beta)$. This makes $A(X) = A^0(X) + \dots + A^{\dim(X)}(X)$ into a graded ring, called the Chow ring of $X$. We let $B^l(X)$ denote the group of codimension $l$ cycles on $X$ up to algebraic equivalence. Then $B^1(X)$ is the N{\' e}ron--Severi group $\NS(X)$, which is finitely generated by a theorem of N{\' e}ron and Severi. We write $\rho(X)$ for the rank of $\NS(X)$, which is called the Picard number of $X$. The intersection pairing only depends on the algebraic equivalence classes of the cycles involved, and thus descends to the groups $B^l(X)$. We then let $N^l(X)$ denote the group of codimension $l$ cycles on $X$ up to numerical equivalence. It can be shown that $N^1(X)$ is the quotient of $\NS(X)$ by its finite torsion subgroup. 

We also write $A_l(X), B_l(X)$ and $N_l(X)$ for $A^{n - l}(X), B^{n - l}(X)$ and $N^{n - l}(X)$, respectively, where $n = \dim(X)$.

\begin{lemma}[Controlling curve classes]
\label{basis_of_the_curve_classes}
    Let $X$ be an smooth, connected, projective variety of dimension $n$ and let $H \in N^1(X)$ be an ample class. Let $\alpha_1, \dots, \alpha_l$ denote a basis for $N^1(X)_\Q$. Then the classes $(\alpha_1 \cdot H^{n - 2}), \dots, (\alpha_l \cdot H^{n - 2})$ form a basis of $N_1(X)_\Q$.
\end{lemma}
\begin{proof}
    Since the intersection pairing is a perfect pairing on $N^1(X)_\R \times N_1(X)_\R$ \cite[Definition 1.4.25]{Lazarsfeld_positivity_in_algebraic_geometry_I}, these vector spaces must have the same dimension. If the kernel of the linear map $N^1(X)_\R \to N_1(X)_\R$ given by $\beta \mapsto (\beta \cdot H^{n - 2})$ is non-trivial, then it must intersect the ample cone in $N^1(X)_\R$, because this cone is open \cite[Theorem 1.4.23]{Lazarsfeld_positivity_in_algebraic_geometry_I}. However, if $\beta$ is ample then $(\beta \cdot H^{n - 1}) > 0$ so $(\beta \cdot H^{n - 2})$ cannot be numerically trivial. This shows that the linear map is injective. In particular it is an isomorphism.
\end{proof}

If $D_1, \dots, D_l$ are divisors on $X$ and $l > \rho(X)$, then the classes $[D_1], \dots, [D_l]$ in $\NS(X)$ are linearly dependent and Siegel's lemma may be used to produce an integral linear relation of bounded size, as we now show.

\begin{lemma}[Small N{\' e}ron--Severi relations]
\label{small_Neron--Severi_relations}
    Let $X$ be a smooth, irreducible, projective variety with Picard number $\rho$. Let $H$ be an ample class in $\NS(X)$ and let $\alpha_1, \dots, \alpha_\rho$ be linearly independent classes in $\NS(X)$. Let $D_1, \dots, D_l$ be divisors on $X$ with $l > \rho$. Then there exists $\vec{a} \in \Z^l$ with $a_1 D_1 + \dots + a_l D_l$ algebraically equivalent to zero and
    \begin{align*}
        |\vec{a}|_\infty \leq m\left(
        \sqrt{l} \max\{([D_i] \cdot \alpha_j \cdot H^{n - 2}) : 1 \leq i \leq l, 1 \leq j \leq \rho\}
        \right)^{\rho/(l - \rho)},
    \end{align*}
    where $m$ is the exponent of the torsion subgroup of $\NS(X)$.
\end{lemma}
\begin{proof}
    For $\vec{a} \in \Z^l$ let $E = a_1 D_1 + \dots + a_l D_l$. If the class $[E]$ is torsion and $m$ is the exponent of the torsion subgroup of $\NS(X)$ then $mE$ is algebraically equivalent to zero. Thus it suffices to find $\vec{a}$ such that $[E]$ is torsion, and this occurs if and only if $E$ is numerically equivalent to zero. By Lemma \ref{basis_of_the_curve_classes}, a basis of $N_1(X)_\Q$ is given by $(\alpha_1 \cdot H^{n - 2}), \dots, (\alpha_\rho \cdot H^{n - 2})$, and so $E$ is numerically equivalent to zero if and only if $\vec{a}$ is a solution to the system of $\rho$ linear equations
    \begin{align*}
        \sum_{i = 1}^l a_i ([D_i] \cdot \alpha_j \cdot H^{n - 2}) = 0
    \end{align*}
    for $1 \leq j \leq \rho$. By Siegel's lemma \cite[Exercise D.9.]{Hindry--Silverman_book}, a solution $\vec{a} \in \Z^l$ exists satisfying
    \begin{align*}
        |\vec{a}|_\infty \leq \left(
        \sqrt{l} \max\left\{([D_i] \cdot \alpha_j \cdot H^{n - 2}) : 1 \leq i \leq l, 1 \leq j \leq \rho\right\}
        \right)^{\rho/(l - \rho)},
    \end{align*}
    and so $m \vec{a}$ is the desired vector.
\end{proof}

Note that $m = 1$ when $X$ is a curve. Upper bounds on the order of the torsion subgroup of $\NS(X)$ when $X$ is smooth and projective have been provided by Kweon \cite{Kweon_bounds_on_the_torsion_subgroups_of_Neron--Severi_groups} and recently Gu \cite{Gu_on_the_torsion_subgroup_of_the_Neron--Severi_group}, although both involve at least an exponential dependence on the degree of $X$ with respect to a suitable very ample divisor. It follows from the work of Poonen, Testa and Van Luijk \cite[Theorem 8.32]{Poonen--Testa--Van_Luijk_computing_Neron--Severi_groups_and_cycle_class_groups} that the torsion subgroup of $\NS(X)$ is effectively computable.

The adjective ``smooth'' could probably be removed in this section if one works with line bundles and Cartier divisors instead of Weil divisors.

\subsection{Semi-abelian varieties}

Let $k$ be an algebraically closed field. A semi-abelian variety $G$ is an extension
\begin{align*}
    0 \to \G_m^t \to G \to A \to 0
\end{align*}
of an abelian variety $A$ by the split algebraic torus $\G_m^t$. By the Barsotti--Chevalley--Rosenlicht classification, every connected algebraic group not containing an algebraic subgroup isomorphic to the additive group $\G_a$ is a semi-abelian variety.

Semi-abelian varieties are not proper unless they are abelian, and a compactification of them was given by Serre in his appendix to Waldschmidt's book \cite{Waldschmidt_nombres_transcendants_et_groupes_algebriques}. As explained in Vojta's article \cite[Lemma 2.2]{Vojta_integral_points_on_subvarieties_of_semiabelian_varieties_II}, any equivariant compactification of $\G_m^t$---that is, a proper variety $Y$ together with an open immersion $\G_m^t \to Y$ so that the group law extends to a morphism $\G_m^t \times Y \to Y$---gives rise to a compactification $G_Y$ of $G$ such that $G \to A$ extends to a morphism $G_Y \to A$, which is a fibre bundle with fibre $Y$. Following Serre, we use the equivariant compactification associated to the open immersion $\G_m^t \to (\P^1)^t$ sending $z$ to $(z : 1)$, which we denote by $\overline{G}$. This compactification may also be viewed as a fibre product of projective bundles
\begin{align*}
    \overline{G} = \P(O_A \oplus L_1) \times_A \dots \times_A \P(O_A \oplus L_t),
\end{align*}
where $L_1, \dots, L_t$ are line bundles on $A$ each algebraically equivalent to zero. For each $i$, one has two morphisms $A \to \P(O_A \oplus L_i)$ induced by the projections of $O_A \oplus L_i$ onto its two factors. Following Vojta \cite[Section 2]{Vojta_integral_points_on_subvarieties_of_semiabelian_varieties_I} we let $[\infty]_i$ denote the image of the morphism induced by projection onto $O_A$ and $[0]_i$ the image of the morphism induced by projection onto $L_i$, both regarded as closed subvarieties of $\overline{G}$. We call $[\infty]_i$ and $[0]_i$ the boundary components, as the boundary divisor $\tau = \overline{G} \setminus G$ is equal to $[0]_1 + [\infty]_1 + \dots + [0]_t + [\infty]_t$. An ample divisor on $\overline{G}$ is given by $\Delta = \tau + \pi^* D$ for any ample divisor $D$ on $A$, though in fact $\tau$ may be replaced by $[0]_1 + \dots + [0]_t$ since the relation $[0]_i - [\infty]_i = \pi^* L_i$ shows that $[0]_i$ and $[\infty]_i$ are algebraically equivalent.

\begin{lemma}[N{\' e}ron--Severi group of the closure]
\label{Neron--Severi_group_of_the_Zariski_closure}
    Let $X$ be a non-empty irreducible closed subvariety of $G$ and let $Y$ denote the Zariski closure of $X$ in $\overline{G}$. Assume that $Y$ is locally factorial. Then there is an exact sequence
    \begin{align*}
        \Z \cdot [0]_1 + \dots +
        \Z \cdot [0]_t \to
        \NS(Y) \to \NS(X) \to 0.
    \end{align*}
\end{lemma}
\begin{proof}
    We apply the exact sequence in \cite[Proposition II.6.5]{hartshorne1977} to obtain
    \begin{align*}
        \Z \cdot [0]_1 \to A^1(Y) \to A^1(Y \setminus [0]_1) \to 0,
    \end{align*}
    which holds since $Y$ is regular in codimension $1$ (because it is normal) and $[0]_1$ has codimension $1$ in $Y$. Note that $Y$ is not contained in any boundary component because $X$ is non-empty. Applying this exact sequence inductively to $[\infty]_1, [0]_2, \dots, [\infty]_t$, one has
    \begin{align*}
        \sum_{i = 1}^t \Z \cdot [0]_i + \Z \cdot [\infty]_i
        \to
        A^1(Y) \to A^1(X) \to 1.
    \end{align*}
    The $\Z \cdot [\infty]_i$ summands may be removed because $[0]_i$ and $[\infty]_i$ are algebraically equivalent. To prove the result, we pass to algebraic equivalence classes.
\end{proof}

For the proof of Theorem \ref{introduction_Mordell_height_bound}, it will be necessary for the Zariski closure $Y$ of $X$ in $\overline{G}$ to have $\rho(Y) \leq t$. By Lemma \ref{Neron--Severi_group_of_the_Zariski_closure}, this is a matter of understanding $\rho(X)$ and the subgroup of $\NS(Y)$ generated by the restrictions of boundary components, and would automatically hold if $\NS(X)$ were finite. However, we now show that it is not sufficient to take $\NS(X)$ finite, at least when $G$ is an extension by $\G_m$.

\begin{proposition}
\label{finite_NS_implies_curve}
    Let $X$ be an irreducible closed subvariety of $G$ and let $Y$ denote the Zariski closure of $X$ in $\overline{G}$. Assume that $Y$ is smooth. Then one of the following occurs.
    \begin{enumerate}[(1)]
        \item $\dim(X) \leq 1$.
        \item $\NS(Y)$ has rank at least $2$.
        \item $X$ is contained in an abelian subvariety of $G$.
        \item $\pi |_X$ is constant.
    \end{enumerate}
\end{proposition}
\begin{proof}
    Suppose that $Y$ does not intersect any boundary component of $\overline{G}$. Then $X = Y$ is a projective subvariety of $G$, and the inclusion $i : X \to G$ factors through the Albanese morphism $\alpha : X \to \Alb(X)$ via a morphism of algebraic groups $\beta : \Alb(X) \to G$. This is a consequence of the universal property for generalised Jacobians as explained in Serre's book \cite{Serre_algebraic_groups_and_class_fields}. The image of $\beta$ is now an abelian subvariety of $G$ containing $X$, as in (3). Hence we may assume that $Y$ intersects some boundary component $Z$ so that $Y \cap Z$ is a non-zero effective divisor on $Y$. Assuming $\dim(X) \geq 2$ and $\pi |_X$ is non-constant, we will show that $[Z]|_Y$ and $\pi^* \alpha |_Y$ are linearly independent in $\NS(Y)$, where $\alpha \in \NS(A)$ is an ample class. Since $\pi |_Y$ cannot be constant, we may choose a curve $C$ in $Y \cap Z$ such that $\pi |_C$ is non-constant. Then $([C]|_Y \cdot [Z]|_Y) = ([C]|_Z \cdot [Z]|_Z) = 0$ because $[Z] |_Z = 0$ in $\NS(Z)$. This fact, which holds also on the level of Chow groups, follows from a computation of the Chow ring of projective bundles \cite[Theorem 9.6]{Eisenbud--Harris_3264_and_all_that}, which can easily be generalised to products of projective bundles. On the other hand, we use the projection formula to compute
    \begin{align*}
        ([C] |_Y \cdot \pi^* \alpha |_Y) =
        ([C] \cdot \pi^* \alpha) =
        (\pi_* [C] \cdot \alpha) =
        \deg(\pi |_C) (\pi(C) \cdot \alpha) > 0.
    \end{align*}
    Now if $[Z] |_Y$ and $\pi^* \alpha |_Y$ are linearly dependent in $\NS(Y)$ then $[Z] |_Y = 0$. This is impossible by the Nakai--Moishezon criterion, which states that we must have $([Z]|_Y \cdot \beta) > 0$ for any ample class $\beta$ in $\NS(Y)$.
\end{proof}

\subsection{Heights}
\label{preliminaries/heights}

We will use the theory of adelic divisors developed in the work of Balla{\" y} and Sombra \cite{Ballay--Sombra_approximation_of_adelic_divisors_and_equidistribution_of_small_points}. Since $[N]^* [\zeta]_i = [\zeta]_i$ for $\zeta \in \{0, \infty\}$, there exists a canonical adelic divisor $\overline{[\zeta]_i}$ over $[\zeta]_i$ \cite[Section 9.1]{Ballay--Sombra_approximation_of_adelic_divisors_and_equidistribution_of_small_points}, such that the corresponding height function, which we denote simply by $h_{i, \zeta}$ satisfies $h_{i, \zeta}(N x) = |N| h_{i, \zeta}(x)$ for all integers $N$ and $x \in G(\overline{k})$. Following Bertrand, we write $h_\tau$ for the height function
\begin{align*}
    h_\tau(x) = h_{1, 0}(x) + \dots + h_{t, 0}(x) + h_{1, \infty}(x) + \dots + h_{t, \infty}(x)
\end{align*}
associated to the boundary divisor $\tau$. Bertrand gave an alternative description of $h_\tau$, which we now describe.

\begin{lemma}[Extension of continuous homomorphisms]
    Let $v$ be a place of $k$. The restriction $\Hom(G(k_v), \R) \to \Hom(\G_m^t(k_v), \R)$ is an isomorphism, where $\Hom(A, B)$ denotes the group of continuous homomorphisms between topological groups $A$ and $B$.
\end{lemma}
\begin{proof}
    By applying the long exact sequence in cohomology of $G_{k_v}$-modules to the exact sequence
    \begin{align*}
        0 \to \G_m^t(\overline{k}_v) \to G(\overline{k}_v) \to A(\overline{k}_v) \to 0
    \end{align*}
    we obtain the exact sequence
    \begin{align*}
        0 \to \G_m^t(k_v) \to G(k_v) \to A(k_v) \to H^1(G_{k_v}, \G_m^t(\overline{k}_v)),
    \end{align*}
    and the last term vanishes by Hilbert's theorem 90. We apply the contravariant $\Hom(\cdot, \R)$ functor in the category of locally compact abelian groups to obtain
    \begin{align*}
        0 \to \Hom(A(k_v), \R) \to
        \Hom(G(k_v), \R) \to 
        \Hom(\G_m^t(k_v), \R).
    \end{align*}
    If $v$ is an archimedean place then $A(k_v)$ is compact so $\Hom(A(k_v), \R) = 0$. If $v$ is non-archimedean then a result of Mattuck \cite{Mattuck_abelian_varieties_over_p-adic_ground_fields} states that $A(k_v)$ contains a subgroup topologically isomorphic $O_{k_v}^g$ with finite index. Since every continuous group homomorphism $O_{k_v} \to \R$ is trivial, any continuous group homomorphism $A(k_v) \to \R$ must have image a finite subgroup of $\R$. Then $A(k_v) \to \R$ must likewise be trivial.

    The functor $\Hom(\cdot, B)$ is not generally exact for topological groups $B$, and we would like to measure the failure of exactness using an Ext group. Despite the fact that the category of locally compact abelian groups is not abelian, the theory of Hoffman and Spitzweck \cite[Definition 4.11]{Hoffmann--Spitzweck_homological_algebra_with_locally_compact_abelian_groups} allows us to define an Ext group such that the sequence
    \begin{align*}
        0 \to \Hom(G(k_v), \R) \to \Hom(\G_m^t(k_v), \R) \to
        \Ext^1(A(k_v), \R)
    \end{align*}
    is exact. Now $\Ext^1(A(k_v), \R) = 0$ since $\R$ is an injective object in the category of locally compact abelian groups \cite[Proposition 4.14 (vii)]{Hoffmann--Spitzweck_homological_algebra_with_locally_compact_abelian_groups}.
\end{proof}

In particular, the continuous group homomorphism $l_v : \G_m^t(k_v) \to \R$ defined by $l_v(\vec{x}) = \log(|x_1|_v \dots |x_t|_v)$ extends to a continuous group homomorphism $G(k_v) \to \R$, which we continue to call $l_v$.

\begin{proposition}[Alternative description of $h_\tau$]
    \cite[Proposition 4]{Bertrand_minimal_heights}
    \label{alternative_description_of_boundary_height}
    For all $x \in G(k)$ we have
    \begin{align*}
        h_\tau(x) = \sum_{v \in M_k} |l_v(x)|,
    \end{align*}
    where $M_k$ denotes the set of places of $k$.
\end{proposition}

As a consequence we have $h_\tau(x + y) \leq h_\tau(x) + h_\tau(y)$ for all $x, y \in G(\overline{k})$.

We now discuss canonical heights on $A$. Thus we choose an ample, symmetric divisor $D$ on $A$, and associated to $D$ we have a canonical height function $h_D$ satisfying $h_D(Nx) = N^2 h_D(x)$ for $x \in A(\overline{k})$. There is also the canonical height pairing $\langle x, y \rangle_D$ for $x, y \in A(\overline{k})$.

The following lemma is a variant of an inequality appearing in the work of Stroeker and Tzanakis \cite[Inequality 1]{Stroeker--Tzanakis_solving_elliptic_diophantine_equations} and the book of Smart \cite[Lemma XIII.3]{Smart_the_algorithmic_resolution_of_diophantine_equations}. A similar inequality appears in the work of Veneziano and Viada \cite[Lemma 3.5]{Veneziano--Viada_explicit_height_bounds_for_K-rational_points}, with an apparently better constant $c_1$ which depends only on the rank $r$ and not on the regulator $\det\langle x_i, x_j \rangle_D$, however that inequality requires one to select a particular basis of the group generated by $x_1, \dots, x_r$.

\begin{lemma}[Height growth]
    \label{height_growth}
    Let $x_1, \dots, x_r \in A(k)$ be linearly independent points satisfying $h_D(x_1) + \dots + h_D(x_r) \leq H$. Then for all $\vec{n} \in \Z^r$, we have
    \begin{align*}
        h_D(n_1 x_1 + \dots + n_r x_r)
        \geq 
        c_5
        |\vec{n}|_2^2,
    \end{align*}
    where $c_5 = \det\langle x_i, x_j \rangle_D \max\{1, r - 1\}^{r - 1}H^{1 - r}$. 
\end{lemma}
\begin{proof}
    Since $h_D$ is a quadratic form on the free subgroup of $A(k)$ generated by $x_1, \dots, x_r$, we can write
    \begin{align*}
        h_D(n_1 x_1 + \dots + n_r x_r) =
        \vec{n}^t \Omega \vec{n}
    \end{align*}
    for some real, symmetric, positive definite matrix $\Omega$. There exists an orthogonal matrix $U$ such that $\Omega = U^t V U$, where $V$ is the diagonal matrix whose entries are the eigenvalues $0 < \lambda_1 \leq \dots \leq \lambda_r$ of $\Omega$. Then
    \begin{align*}
        h_D(n_1 x_1 + \dots + n_r x_r) =
        (U\vec{n})^t V (U \vec{n}) =
        \sum_{i = 1}^r \lambda_i (U\vec{n})_i^2 \geq
        \lambda_1 |U\vec{n}|_2^2 = \lambda_1|\vec{n}|_2^2,
    \end{align*}
    where in the final line we have used the fact that $U$ is orthogonal. It remains to provide a lower bound for $\lambda_1$. If $r = 1$ we have $\lambda_1 = h_D(x_1)$ and if $r > 1$ we have
    \begin{align*}
        \det\langle x_i, x_j \rangle_D = \lambda_1 \dots \lambda_r \leq \lambda_1 \left( \frac{1}{r - 1}\sum_{i = 1}^r
        \lambda_i
        \right)^{r - 1} =
        \lambda_1 \left(\frac{1}{r - 1} \sum_{i = 1}^{r} h_D(x_i) \right)^{r - 1}.
    \end{align*}
    This proves the lemma.
\end{proof}

An ample height on $G$ can now be defined by $h_G(x) = h_\tau(x) + h_D(x)$. We shall need upper bounds for these heights on a finitely generated subgroup of $G(k)$. We note that for $h_\tau$, such upper bounds were obtained by Serre in his appendix to Waldschmidt's book \cite{Waldschmidt_nombres_transcendants_et_groupes_algebriques}. Using Bertrand's description of $h_\tau$, we are able to make these upper bounds explicit.

\begin{lemma}
    [Height upper bounds]
    \label{height_upper_bounds}
    Let $x_1, \dots, x_r \in G(k)$ and let $H = h_G(x_1) + \dots + h_G(x_r)$. Then
    \begin{align*}
        h_D(n_1 x_1 + \dots + n_r x_r) &\leq H|\vec{n}|_2^2, \\
        h_\tau(n_1 x_1 + \dots + n_r x_r) &\leq H|\vec{n}|_2, \\
        h_G(n_1 x_1 + \dots + n_r x_r) &\leq H |\vec{n}|_2^2,
    \end{align*}
    for all $\vec{n} \in \Z^r$.
\end{lemma}
\begin{proof}
    Let $x = n_1 x_1 + \dots + n_r x_r$. By the Cauchy--Schwartz inequality, applied first for the quadratic form $h_D$ and then for the inner product in Euclidean space, one has
    \begin{align*}
        h_D(x) &= \sum_{i = 1}^r \sum_{j = 1}^r 
        |n_i| |n_j| \langle \pi(x_i), \pi(x_j) \rangle_D
        \\ &\leq
        \left(
        \sum_{i = 1}^r 
        |n_i| h_D(x_i)^{1/2}
        \right)^2
        \\ &\leq
        \left(
        \sum_{i = 1}^r h_D(x_i)
        \right) |\vec{n}|_2^2
        \\ &\leq H |\vec{n}|_2^2.
    \end{align*}
    This proves the first inequality. For the second, we know from  $h_\tau(x + y) \leq h_\tau(x) + h_\tau(y)$ for all $x, y \in G(k)$. From this it is clear that
    \begin{align*}
        h_\tau(x) \leq \sum_{i = 1}^r |n_i| h_\tau(x_i)
        \leq
        \left(
        \sum_{i = 1}^r h_\tau(x_i)^2
        \right)^{1/2}
        |\vec{n}|_2
        \leq H |\vec{n}|_2
    \end{align*}
    which is the second sought inequality. For the third, we start from the penultimate step in the derivation of the first two inequalities. Thus
    \begin{align*}
        h_G(x) \leq
        \left(
        \sum_{i = 1}^r h_\tau(x_i)^2
        \right)^{1/2}
        |\vec{n}|_2
        + 
        \left(
        \sum_{i = 1}^r h_D(x_i)
        \right)
        |\vec{n}|_2^2
        \leq
        \left(
        \sum_{i = 1}^r h_G(x_i)
        \right)
        |\vec{n}|_2^2,
    \end{align*}
    as required.
\end{proof}

We shall need a lemma that refines the fact that Weil heights associated to divisors that are algebraically equivalent to zero are always dominated by the Weil heights associated to ample divisors. A similar statement appears in the visionary work of Lang \cite[\S 4]{Lang_integral_points_on_curves}, which he attributes to Siegel \cite{Siegel_on_some_applications} in the case $X$ a curve (see also the translation \cite{Fuchs--Zannier_Siegel_translation}). We state the quasi-equivalence of heights here in the setting of adelic divisors so that it may apply to the heights $h_{i, \zeta}$ and $h_D$, but the proof is identical to the one in the book of Hindry and Silverman \cite[Theorem B.5.9]{Hindry--Silverman_book}. A different kind of argument involving auxiliary polynomials can be found in Masser's book \cite{Masser_auxiliary_polynomials_in_number_theory}, and has been used by Habegger \cite{Habegger_quasi-equivalence_of_heights_and_Runges_theorem} to prove explicit versions of Lemma \ref{quasi-equivalence_of_heights} for curves in $\P^1 \times \P^1$.

\begin{lemma}[Quasi-equivalence of heights]
\label{quasi-equivalence_of_heights}
    Let $X$ be a smooth projective variety defined over a number field $k$. Let $\overline{D}$ and $\overline{E}$ be adelic divisors on $X$ with $D$ ample and $E$ algebraically equivalent to zero. Then there exists an effectively computable constant $c_6$, depending on $X, \overline{D}$ and $\overline{E}$, such that
    \begin{align*}
        |h_{\overline{E}}(x)| \leq c_6\left(1 + h_{\overline{D}}(x)^{1/2}\right)
    \end{align*}
    for all $x \in X(\overline{k})$.
\end{lemma}

\subsection{O-minimal structures}

We recall some aspects of o-minimal geometry. For more details, one can consult the book of Van den Dries \cite{Van_den_Dries_tame_topology_and_o-minimal_structures}. Let us just say that a structure $S$ prescribes a collection of subsets of each Euclidean space $\R^n$, that are then said to be definable in the structure $S$, or $S$-definable. If the only $S$-definable subsets of $\R$ are finite unions of points and intervals, then the structure $S$ is said to be o-minimal. 

The structure consisting of the semi-algebraic subsets of Euclidean space is denoted $\R_\mathrm{alg}$ and is contained in every other structure. The fact that a semi-algebraic set remains semi-algebraic under a coordinate projection is usually attributed to Tarski and Seidenberg \cite{Tarski_a_decision_method_for_elementary_algebra_and_geometry}. This is a property known as quantifier elimination for the structure $\R_{\rm alg}$, and it shows that $\R_{\rm alg}$ is an o-minimal structure. Wilkie showed that $\R_{\exp}$ is o-minimal, and it is the smallest structure in which the real exponential function is definable.

The significance of o-minimal structures in our arguments lies in the Pila--Wilkie theorem and its variants. The multiplicative Weil height on the rational numbers is $H(a/q) = \max(|a|, q)$ for coprime integers $a$ and $q > 0$, and is extended to $\vec{a} \in \Q^n$ by $H(\vec{a}) = \max\{H(a_i) : 1 \leq i \leq n\}$. For $X \subseteq \R^n$, definable in an o-minimal structure, we let $X^{\rm alg}$ denote the algebraic part of $X$, which is the union of all semi-algebraic subsets of $X$ having positive dimension, and we let $X^{\rm trans} = X \setminus X^{\rm alg}$ denote the transcendental part. We also let
\begin{align*}
    Y(\Q, N) = \{\vec{a} \in Y \cap \Q^n : H(\vec{a}) \leq N\}
\end{align*}
for a subset $Y$ of $\R^n$. Pila and Wilkie proved \cite[Theorem 1.8]{Pila--Wilkie_the_rational_points_on_definable_set} that if $X$ is definable in an o-minimal structure, then
\begin{align*}
    |X^{\mathrm{trans}}(\Q, N)| \ll_\eps N^\eps
\end{align*}
for every $N \geq 1$ and every $\eps > 0$.

We will need to use a version of the o-minimal point counting theorem with effective constants for a structure in which the restricted exponential maps of semi-abelian varieties are definable. In \cite[Theorem 20]{Binyamini_log-Noetherian_functions}, Binyamini proved an effective o-minimal counting theorem for definable sets in so-called effectively o-minimal structures. As explained in \cite[Section 7.3]{Binyamini_log-Noetherian_functions}, the structure $\R_{\mathrm{LN, PF}}$ generated by log noetherian and unrestricted Pfaffian functions is effectively o-minimal. In Section \ref{finite_rank_groups/definability} we show that the restricted exponential maps of semi-abelian varieties are definable in $\R_{\mathrm{LN, PF}}$.

There is also the effective result \cite{Binyamini--Jones--Schmidt--Thomas_an_effective_Pila--Wilkie_theorem_for_sets_definable_using_Pfaffian_functions} of Binyamini, Jones, Schmidt and Thomas on the Pfaffian structure, but it is not clear to us that the restricted exponential maps of abelian varieties are Pfaffian.

\begin{theorem}[Effective point counting]
    \cite[Theorem 1]{Binyamini_density_of_algebraic_points_on_noetherian_varieties}
    \label{effective_point_counting}
    Let $X \subseteq \R^n$ be definable in $\R_{\mathrm{LN, PF}}$. Then for every $\eps > 0$ and every $N \geq 1$ we have
    \begin{align*}
        |X^{\mathrm{trans}}(\Q, N)| \leq c_7 N^\eps,
    \end{align*}
    where $c_7(X, \eps) > 0$ is a constant that is effectively computable from $\eps$ and the format of $X$.
\end{theorem}
\section{Effective height bound for finitely generated groups}
\label{finitely_generated_groups}

We first prove Theorem \ref{introduction_Mordell_height_bound} when the torsion point $y$ is absent.

\begin{theorem}[Free Mordell]
\label{Mordell_height_bound}
    Let $G$ be a semi-abelian variety defined over a number field $k$, which is an extension of an abelian variety $A$ by the algebraic torus $\G_m^t$. Let $\pi$ denote the abelian quotient morphism $A \to G$. Let $X$ be a closed subvariety of $G$. Let $x_1, \dots, x_r \in G(k)$. Suppose the following hold.
    \begin{enumerate}
        \item The N{\' e}ron--Severi group of $X$ is finite.
        \item The points $\pi(x_1), \dots, \pi(x_r)$ are linearly independent.
    \end{enumerate}
    Then every $\vec{n} \in \Z^r$ with $n_1 x_1 + \dots + n_r x_r \in X(k)$ satisfies either
    \begin{align*}
        |\vec{n}|_2 &\leq c_1
        R^{-1} \left(H^{2r - 1}\max\{1, H\}\right)^{1/2}
    \end{align*}
    or $h_G(n_1 x_1 + \dots + n_r x_r) < 1$, where $c_1$ is an effectively computable constant depending only on $G$ and $X$, and
    \begin{align*}
        R(x_1, \dots, x_r) &= 
        \det\langle \pi(x_i), \pi(x_j) \rangle_D
        \max\{1, r - 1\}^{r - 1}, \\
        H(x_1, \dots, x_r) &=
        \sum_{i = 1}^r h_G(x_i).
    \end{align*}
\end{theorem}
\begin{proof}
    Let $Y$ denote the Zariski closure of $X$ in $\overline{G}$, so that $\NS(Y)$ is generated by $\NS(X)$ and the restrictions of boundary components $[0]_i$. If the boundary components generate a subgroup of rank $l$, then we may choose a permutation $\sigma$ of $\{1, \dots, l\}$ so that $[0]_{\sigma(1)}|_Y, \dots, [0]_{\sigma(l)}|_Y$ are linearly independent in $\NS(Y)$. After reordering the torus factors of $G$, we may assume that $\sigma$ is the identity. If $D$ denotes an ample, symmetric divisor on $A$, then $[0]_1 |_Y, \dots, [0]_l |_Y, \pi^* [D] |_Y$ must be linearly dependent in $\NS(Y)$ by Lemma \ref{Neron--Severi_group_of_the_Zariski_closure}. Using Lemma \ref{small_Neron--Severi_relations}, there exist $\vec{a} \in \Z^l$ and $b \in \Z$ such that $a_1 [0]_1 |_Y + \dots + a_l [0]_l |_Y + b \pi^* [D] |_Y = 0$ and 
    \begin{align*}
        |\vec{a}|_\infty \leq 
        m
        \left(
        \sqrt{l + 1}\max\left\{
        ([0]_i \cdot [0]_j \cdot [\Delta]^{n - 2})
        \right\}
        \right)^l
        \leq
        m\left(
        \sqrt{l + 1} \deg_\Delta(X)
        \right)^l,
    \end{align*}
    where $\Delta = \tau + \pi^* D$ is the ample divisor on $\overline{G}$. Let $c_8$ denote the right hand side of the last displayed equation. We are not concerned about the upper bounds on $b$, but note that it cannot vanish, since the classes of the boundary components $[0]_1, \dots, [0]_l$ are linearly independent in $\NS(Y)$.

    We now use quasi-equivalence of heights (Lemma \ref{quasi-equivalence_of_heights}), to obtain
    \begin{align*}
        b h_D(\pi(x)) \leq
        c_6(1 + h_G(x)^{1/2})
        + c_8\sum_{i = 1}^l h_{i, 0}(x)
    \end{align*}
    for all $x \in X(\overline{k})$. We may assume that $h_G(x) \geq 1$ at this stage, so that the previous height inequality becomes
    \begin{align*}
        b h_D(\pi(x)) \leq
        2c_6 h_G(x)^{1/2}
        + c_8\sum_{i = 1}^l h_{i, 0}(x).
    \end{align*}
    Now suppose $x = n_1 x_1 + \dots + n_r x_r$ for some vector $\vec{n} \in \Z^r$. By the height upper bounds in Lemma \ref{height_upper_bounds}, the right hand side of the last inequality can be estimated
    \begin{align*}
        2c_6 h_G(x)^{1/2}
        + c_8\sum_{i = 1}^l h_{i, 0}(x)
        \leq
        \left(2c_6H^{1/2} + 
        Hc_8
        \right)
        |\vec{n}|_2,
    \end{align*}
    where $H = h_G(x_1) + \dots + h_G(x_r)$. Combining this with the height growth (Lemma \ref{height_bound_for_nx}), we obtain the upper bound
    \begin{align*}
        |\vec{n}|_2 \leq 
        \frac{1}{c_5}
        \left(2c_6H^{1/2} + 
        c_8 H
        \right)
        \leq
        2\max\{2c_6, c_8\}\max\{H^{1/2}, H\} R H^{r - 1}
    \end{align*}
    for points $x \in X(k) \cap \Gamma$ satisfying $h_G(x) \geq 1$, where
    \begin{align*}
        R = \det\langle \pi(x_i), \pi(x_j) \rangle_{D} \max\{1, r - 1\}^{r - 1}.
    \end{align*}
    In particular, one may take $c_1 = 2\max\{2c_6, c_8\}$.
\end{proof}

\begin{corollary}[Mordell + torsion]
\label{finitely_generated_Mordellic_height_bound}
    Let $G, X$ and $x_1, \dots, x_r \in G(k)$ be as in Theorem \ref{Mordell_height_bound}. Then every $\vec{n} \in \Z^r$ with $y + n_1 x_1 + \dots + n_r x_r \in X(\overline{k})$ for a torsion point $y \in G(\overline{k})$ satisfies either
    \begin{align*}
        |\vec{n}|_2 \leq c_1 R^{-1} \left(H^{2r - 1} \max\{1, H\}\right)^{1/2}
    \end{align*}
    or $h_G(n_1 x_1 + \dots + n_r x_r) < 1$, where $c_1, H$ and $R$ are as in Theorem \ref{Mordell_height_bound}.
\end{corollary}
\begin{proof}
    It suffices to show that when Theorem \ref{Mordell_height_bound} is applied to the translate $t_y^{-1}(X)$ of $X$ by $y$, the constant $c_1$ is bounded independently from $y$. For this it is enough to show that $c_6(t_y^{-1}(X))$ and $\deg(t_y^{-1}(X))$ are independent of $y$. Let $Y$ denote the Zariski closure of $X$ in $\overline{G}$. Then
    \begin{align*}
        \deg(t_y^{-1}(X)) =
        (t_y^* [Y] \cdot [\Delta]^n) =
        ([Y] \cdot (t_{-y}^* [\Delta])^n)
    \end{align*}
    and we have
    \begin{align*}
        t_{-y}^* [\Delta] = [G_\infty] + t_{-y}^* \pi^* [D] =
        [G_\infty] + \pi^* (t_{-\pi(y)}^* [D] - [D]) + \pi^* [D].
    \end{align*}
    The class of the divisor $t_{-\pi(y)}^* D - D$ in $\Pic(A)$ is the image of $-\pi(y)$ under the polarisation $\phi_D : A \to A^\vee$ determined by $D$. In particular, it lies in $\Pic^0(A)$, and hence $\deg(t_y^{-1}(X)) = \deg(X)$. If $z \in X(\overline{k})$ and $x = y + z$ then
    \begin{align*}
        \left|
        bh_D(\pi(x)) +
        \sum_{i = 1}^l a_i h_{i, 0}(x)
        \right|
        &=
        \left|
        bh_D(\pi(z)) +
        \sum_{i = 1}^l a_i h_{i, 0}(z)
        \right|
        \\ &\leq
        c_6(X)\left(1 + h_G(z)^{1/2}\right) \\ &=
        c_6(X)\left(1 + h_G(x)^{1/2}\right).
    \end{align*}
    Therefore the constant $c_6(X)$ is permissible in Lemma \ref{quasi-equivalence_of_heights} applied to $t_y^{-1}(X)$, which completes the proof.
\end{proof}

By following the method of Corollary \ref{finitely_generated_Mordellic_height_bound}, the constant $c_6(t_x(X))$ can be estimated in terms of $h_G(x)$ and $c_6(X)$. It follows that if a point of $X(\overline{k})$ is of the form $x + y$ where $x \in \Gamma$ and $h_G(y) \leq \eps$, then $x$ lies in a finite, computable set $S$ depending on $\eps, G$ and $X$. By applying our Theorem \ref{Mordell--Lang_bound}, one can even assume only that $x \in \Gamma^{\mathrm{div}}$ and still obtain such a set $S$. This reduces the effective ``Mordell--Lang plus Bogomolov'' problem to effective Bogomolov for the finitely many translates of $X$ by $x \in S$. Since we do not have anything to say on the latter problem, we do not pursue this further.

We now explain how to obtain a lower bound for the regulator $\det\langle x_i, x_j \rangle_D$ in terms of standard quantities in the Diophantine geometry of abelian varieties, as mentioned in the introduction (Proposition \ref{introduction_regulator_lower_bound}). As in the article \cite{regulator_lower_bounds} of Autissier, Hindry and Pazuki, one can obtain a lower bound for the regulator $\det \abcanhtpairing{x_i}{x_j}$ as soon as one can count points of bounded height in the subgroup generated by $x_1, \dots, x_r$ independently from the regulator. For this purpose, the following nice result of Gaudron and R{\' e}mond suffices.

\begin{theorem}
    [Counting small points, \cite{small_points_on_an_abelian_variety}]
    \label{the_number_of_small_points}
    Let $A$ be an abelian variety defined over a number field $k$ of degree $d$. Let $h_F(A)$ denote the Faltings height of $A$. Let $D$ be an ample, symmetric divisor on $A$. Then
    \begin{align*}
        \left|
        \left\{
        x \in A(k) : 
        h_D(x) \leq
        \frac{1}{256 g d}
        \right\}
        \right|
        \leq
        c_2
        d^g
        \max\{1, h_F(A), \log h^0(A, D), 
        \log d\}^g,
    \end{align*}
    where $c_2 = 9880$ if $g = 1$ and $c_2 = (200g)^{2g^2}$ if $g > 1$.
\end{theorem}

\begin{lemma}[Regulator lower bound]
\label{regulator_lower_bound}
    Let $x_1, \dots, x_r \in A(k)$ be linearly independent points. Then
    \begin{align*}
        \left(\det\langle x_i, x_j \rangle\right)^{-1}
        \leq
        3 (256dgr)^r c_2^2 d^{2g}
        \max\{1, h_F(A), \log h^0(A, D), \log d\}^{2g},
    \end{align*}
    where $c_2$ is as in Theorem \ref{the_number_of_small_points}.
\end{lemma}
\begin{proof}
    The proof of the regulator lower bound in \cite[Lemma 3.4]{regulator_lower_bounds} requires some slight modifications so that it holds for arbitrary finitely generated subgroups $\Gamma$ of $A(k)$. We explain this here for the benefit of the reader. Let $K$ denote the subset of $\Gamma \otimes \R$ consisting of points $x$ with $h_D(x) \leq h$. A (sharp) lower bound on $|K \cap \Gamma|$ in terms of the volume of $K$ and $r$ was obtained by Blichfeldt and Van der Corput. In this case it gives
    \begin{align*}
        |K \cap \Gamma| \geq \frac{(\pi h)^{r/2}}{2^r (\det \langle x_i, x_j \rangle_D)^{1/2}\Gamma(1 + r/2)}.
    \end{align*}
    Therefore $\det \langle x_i, x_j \rangle_D \geq h^r r^{-r} |K \cap \Gamma|^{-2}/3$.  By Theorem \ref{the_number_of_small_points}, we now obtain the lower bound
    \begin{align*}
        \det \langle x_i, x_j \rangle_D &\geq
        \frac{1}{3}(256dgr)^{-r} c_2^{-2} d^{-2g}
        \max\{1, h_F(A), \log h^0(A, D), \log d\}^{-2g}
    \end{align*}
    as required.
\end{proof}
\section{Effective height bound for finite rank groups}
\label{finite_rank_groups}

Let $G$ be a semi-abelian variety and $X$ a closed subvariety of $G$ of dimension $n$. Let $\Gamma$ be a free subgroup of $G(k)$ of rank $r$ such that $\pi(\Gamma)$ also has rank $r$, where $\pi : G \to A$ is the abelian quotient morphism. Recall that
\begin{align*}
    \Gamma^{\mathrm{div}} = \{x \in G(\overline{k}) : \exists N \in \Z_{\geq 0}, N x \in \Gamma\}
\end{align*}
is the division hull of $\Gamma$, the smallest divisible subgroup of $G(\overline{k})$ containing $\Gamma$. Also let $X^\circ$ denote the complement of all algebraic subgroups of positive dimension contained in $X$. In this section we work under the assumption that $\NS(X)$ is finite and prove that if $x \in X^\circ(\overline{k}) \cap \Gamma^{\mathrm{div}}$ then $N x \in \Gamma$ for some positive integer
\begin{align*}
    N \leq c_3 \max\left\{1, R^{-1} \left(H^{2r - 1} \max\{1, H\}\right)^{1/2}\right\},
\end{align*}
where $c_3$ is an effectively computable constant depending only on $G$ and $X$. The other assertions of Theorem \ref{introduction_Mordell--Lang_bound} follow quickly from this one, as explained at the end of this section.

\subsection{Definability}
\label{finite_rank_groups/definability}

The exponential map $\exp_G : \Lie(G) \to G^{\an}$ is a surjective morphism of complex Lie groups. Its kernel $\Lambda_G \subseteq \Lie(G)$ is the lattice of periods of $G$. Similarly, we have the exponential map $\exp_A : \Lie(A) \to A^{\an}$, also surjective, and the lattice of periods $\Lambda_A$. There is naturally an extension of tangent spaces
\begin{align*}
    0 \to \C^t \to \Lie(G) \to \Lie(A) \to 0
\end{align*}
and of period lattices
\begin{align*}
    0 \to (2\pi i \Z)^t \to \Lambda_G \to \Lambda_A \to 0.
\end{align*}
Let $F_A$ be a (compact) fundamental domain for the action of $\Lambda_A$ on $\Lie(A)$, and let $F_G$ be a fundamental domain for the action of $\Lambda_G$ on $\Lie(G)$. Then $F_G$ is non-compact owing to the fact that $2\pi i \Z$ is not a full rank lattice in $\C$.

Suppose that $A$ carries a principal polarisation $\phi_D : A \to A^\vee$ associated to the ample, symmetric divisor $D$. Then $\Lambda_A$ may be assumed to take the form $\Z^g + \tau \Z^g$, where $\tau$ is a $g \times g$ matrix lying in the Siegel upper half space. Riemann's theta function is defined by
\begin{align*}
    \vartheta(\vec{z}; \tau) = 
    \sum_{\vec{n} \in \Z^g} \exp\left(2\pi i
    \left(
    \frac{1}{2}\vec{n}^t \tau \vec{n} + 2\pi i \vec{n}^t \vec{z}
    \right)
    \right).
\end{align*}
This function is significant because for $\vec{a} \in ((1/d)\Z/\Z)^g$ the twisted theta functions
\begin{align*}
    \vartheta
    (\vec{z}; \vec{a}, \tau) =
    \sum_{\vec{n} \in \Z^g} \exp\left(
    2\pi i\left(
    \frac{1}{2d} \vec{n}^t \tau \vec{n} + \vec{n}^t (\vec{a} + \vec{z})
    \right)
    \right)
\end{align*}
form a basis of the vector space $\exp_A^* H^0(A, d D)$. In particular, if $d D$ is very ample and $A \to \P(H^0(A, dD))$ is the associated embedding, then the twisted theta functions parameterise the image via the composition $\Lie(A) \to \P(H^0(A, dD))$. See Mumford \cite{Mumford_Tata_lectures_on_theta_I} or Faltings--W{\" u}stholz \cite{Faltings--Wustholz} for more details regarding the parameterisation of abelian varieties by theta functions. From Binyamini's article \cite[Section 3.4]{Binyamini_density_of_algebraic_points_on_noetherian_varieties} we know that abelian functions are noetherian, and the complexity can, in principle, be estimated effectively. In particular, the restriction $\exp_A |_{F_A}$ of the exponential map to the fundamental domain $F_A$ is definable in the structure of noetherian functions.

A method for obtaining the functions implicit in the composition $\Lie(G) \to \P(H^0(\overline{G}, d \Delta))$ was given by Faltings and W{\" u}stholz \cite{Faltings--Wustholz}, where $\Delta$ is the ample divisor on $\overline{G}$ in Section \ref{preliminaries}. As an extension, $G$ is determined by $t$ line bundles whose classes lie in $\Pic^0(A)$. They are exactly the line bundles $L_1, \dots, L_t$ appearing in the projective bundle description of $\overline{G}$ in Section \ref{preliminaries}. By the Appell--Humbert theorem, each line bundle is of the form $L(0, \gamma)$ for a certain character $\gamma : \Lambda_A \to S^1$ of the period lattice, given by
\begin{align*}
    \gamma(\vec{u}) =
    \exp\left(
    2\pi i(\vec{l}, \vec{u})
    \right)
\end{align*}
for some $\vec{l} \in \Lie(A)$. Here, $E$ denotes the Riemann form associated to the principal polarisation on $A$. In this way, we have $t$ vectors $\vec{l}_1, \dots, \vec{l}_t \in \Lie(A)$, one for each line bundle, which can also be regarded as logarithms for the point in $A^\vee(\C)^t = \Ext^1(A, \G_m^t)$ determined by the extension.

As explained in the article of Faltings and W{\" u}stholz \cite{Faltings--Wustholz}, the functions
\begin{align*}
    \vartheta(\vec{z} + b_1 \vec{l}_1 + \dots + b_t \vec{l}_t; \vec{a}, \tau)
    \exp\left(
    2\pi i (\vec{z} \cdot (b_1\vec{l}_1 + \dots + b_t \vec{l}_t)) + \vec{b} \cdot \vec{t}
    \right)
\end{align*}
for $(\vec{a}, \vec{b}) \in ((1/d)\Z/\Z)^{g + t}$ now form a basis for $H^0(\overline{G}, d \Delta)$.

\begin{proposition}[Definability of the exponential map]
\label{definability_of_exponential_map}
    The restricted exponential map $\exp_G |_{F_G}$ is definable in the o-minimal structure $\R_{\mathrm{LN}, \mathrm{PF}}$ generated by restricted log noetherian and unrestricted Pfaffian functions.
\end{proposition}
\begin{proof}
    The description of $\exp_G |_{F_G}$ given above proves the proposition when $A$ is principally polarised. If $A$ is not principally polarised we may use Zarhin's trick, which states that $A^4$ is always principally polarised. Then $G^4$ is naturally an extension of $A^4$ by $\G_m^{4t}$ and the exponential map of $G^4$ is the cartesian product of the exponential maps.
\end{proof}

\subsection{Large Galois orbits}
\label{finite_rank_groups/large_Galois_orbits}

Let $b \in A(k)$ be a point that is not divisible by $N$ in $G(k)$ and let $a \in G(\overline{k})$ with $N a = b$. For the proof of Theorem \ref{Mordell--Lang_bound} it will be necessary to obtain an effective lower bound for the Galois orbit $|G_k \cdot a|$ in terms of $N$. We will use a method from transcendence theory, which seems to originate in the work of Masser \cite[Corollary]{Masser_small_values_of_the_quadratic_part_of_the_Neron--Tate_height_on_an_Abelian_variety}. In some cases a better dependence on $N$ is possible by studying the associated Kummer representation, for example in the work of Lombardo and Tronto \cite{Lombardo--Tronto_some_uniform_bounds_for_elliptic_curves_over_Q, Lombardo--Tronto_effective_Kummer_theory_for_elliptic_curves, Lombardo_Galois_representations_in_arithmetic_geometry}, but as far as we know this method does not yield results for general abelian varieties over general number fields.

\begin{theorem}[Lehmer lower bound, \cite{small_points_on_an_abelian_variety}]
    \label{Lehmer_lower_bound}
    If $a$ is a non-torsion point of $A(\overline{k})$ and $L = [k(a) : k]$ then
    \begin{align*}
        h_D(a) \geq L^{-1} \left(c_9(g) L \max\{1, h_F(A), \log L\}\right)^{-2g},
    \end{align*}
    where we can take $c_9(1) = 59827$ and $c_9(g) = (6g)^8$.
\end{theorem}

\begin{lemma}[Large Galois orbits]
\label{large_Galois_orbits_via_transcendence}
    For a non-torsion point $b \in A(k)$ and any $a \in A(\overline{k})$ such that $N a = b$ we have
    \begin{align*}
        [k(a) : k]^{1 + 2g} \geq 
        \frac{c_{11}N^2}{\max\{1, \log(c_{10} N^2)\}}.
    \end{align*}
    where one may take
    \begin{align*}
        c_{10} &= \max\{1, h_F(A)\}c_9^{-2g}h_D(b)^{-1}, \\
        c_{11} &= \max\{1, h_F(A)\}^{-2g} c_9^{-2g} h_D(b)^{-1}.
    \end{align*}
\end{lemma}
\begin{proof}
    Let $L = [k(a) : k]$. Then $a$ is non-torsion, and we have
    \begin{align*}
        h_D(b) = N^2 h_D(a) \geq N^2 L^{-1} \left(c_9(g) L \max\{1, h_F(A), \log L\}\right)^{-2g},
    \end{align*}
    by Theorem \ref{Lehmer_lower_bound}, which results in
    \begin{align*}
        L^{1 + 2g} \max\{1, h_F(A), \log L\}^{2g} \geq c_9^{-2g} h_D(b)^{-1} N^2.
    \end{align*}
    If $\log L \geq \max\{1, h_F(A)\}$ then
    \begin{align*}
        L^{1 + 2g} (\log L)^{1 + 2g} \geq \max\{1, h_F(A)\} c_9^{-2g} h_D(b)^{-1} N^2.
    \end{align*}
    Let $c_{10} = \max\{1, h_F(A)\}c_9^{-2g}h_D(b)^{-1}$ so that, using the fact that $L (\log L) \geq x$ implies $L \geq x/\max\{1, \log x\}$, we obtain
    \begin{align*}
        L^{1 + 2g} \geq
        \frac{c_{10} N^2}{\max\left\{1, \log (c_{10} N^2) \right\}}.
    \end{align*}
    On the other hand, when $\log L < \max\{1, h_F(A)\}$ we have
    \begin{align*}
        L^{1 + 2g} \geq \max\{1, h_F(A)\}^{-2g} c_9^{-2g} h_D(b)^{-1} N^2.
    \end{align*}
    If $c_{11} = \max\{1, h_F(A)\}^{-2g} c_9^{-2g} h_D(b)^{-1}$ then $c_{11} \leq c_{10}$ so that regardless of the size of $\log L$ we have
    \begin{align*}
        L^{1 + 2g} \geq 
        \frac{c_{11}N^2}{\max\{1, \log(c_{10} N^2)\}}.
    \end{align*}
\end{proof}

\subsection{Mordell--Lang height bound}
\label{finite_rank_groups/proof_of_height_bound}

\begin{lemma}
\label{height_bound_for_nx}
    Let $x \in X(\overline{k})$, and let $N$ be a positive integer and $\vec{m} \in \Z^r$ be such that $N x = m_1 x_1 + \dots + m_r x_r \in \Gamma$. Then either $h_G(x) \leq N^{-1}$ or
    \begin{align*}
        |\vec{m}|_2 \leq 
        c_1 R^{-1} \left(
        H^{2r - 1} \max\{1, H\}
        \right)^{1/2}
        N^3,
    \end{align*}
    where $c_1, H$ and $R$ are the constants appearing in Theorem \ref{Mordell_height_bound}.
\end{lemma}
\begin{proof}
    If $Nx = y$, then $y \in Y(k) \cap \Gamma$, where $Y = [N](X)$. There is a proper pushforward map $[N]_* : \NS(X) \to \NS(Y)$ satisfying $[N]_* [N]^* \alpha = N \alpha$ since $[N]$ is {\' e}tale \cite[\href{https://stacks.math.columbia.edu/tag/0BCX}{Tag 0BCX}]{stacks-project}. In particular, $\NS(Y)$ has exponent dividing $Nm$ where $m$ is the exponent of $\NS(X)$, and hence is a finite group. If $y = m_1 x_1 + \dots + m_r x_r$, then after applying Theorem \ref{Mordell_height_bound} we obtain either $Nh_G(x) \leq h_G(y) \leq 1$ or
    \begin{align*}
        |\vec{m}|_2 \leq 
        c_1(Y) R^{-1} \left(
        H^{2r - 1} \max\{1, H\}
        \right)^{1/2}.
    \end{align*}
    It suffices to understand the dependence of $N$ in $c_1(Y)$, and for this we show that the coefficients in the quasi-equivalence relation in the proof of Theorem \ref{Mordell_height_bound} only need to be multiplied by $N$ to obtain a constant $c_6(Y) \leq N^3 c_6(X)$. In particular, $c_1(Y) \leq N^3 c_1(X)$.

    Let $z \in Y(\overline{k})$ and choose $w \in X(\overline{k})$ with $N w = z$. Then there are $(\vec{a}, b) \in \Z^l \times \Z$ such that
    \begin{align*}
        \left|
        bh_D(z) + \sum_{i = 1}^l a_i h_{i, 0}(z)
        \right|
        \leq c_6(1 + h_G(z)^{1/2}),
    \end{align*}
    from which we obtain, after multiplying by $N^2$,
    \begin{align*}
        \left|
        b h_D(w)
        +
        \sum_{i = 1}^l a_i N h_{i, 0}(w)
        \right|
        \leq
        c_6(X)N^2(1 + h_G(z)^{1/2})
        \leq
        c_6(X)N^3(1 + h_G(w)^{1/2}).
    \end{align*}
    Hence the coefficients $(N \vec{a}, b) \in \Z^l \times \Z$ furnish a quasi-equivalence relation with $c_6(Y) = c_6(X) N^3$.
\end{proof}

Another important ingredient in the application of the Pila--Zannier strategy is an Ax--Lindemann--Weierstrass theorem. Here we state a version appearing in the work of Peterzil and Starchenko, but we note that it also follows from the so-called Ax--Schanuel theorem \cite[Theorem 1]{Ax_analytic_subgroups_of_algebraic_groups}.

\begin{theorem}[Ax--Lindemann--Weierstrass, \cite{Peterzil--Starchenko_a_note_on_o-minimal_flows}]
    \label{Ax--Lindemann--Weierstrass}
    Let $G$ be a semi-abelian variety over $\C$ and let $Y$ be an irreducible subvariety of $\Lie(G)$. The Zariski closure of $\exp_G(Y)$ is a translate of a connected algebraic subgroup of $G$.
\end{theorem}

We can now prove Theorem \ref{introduction_Mordell--Lang_bound}.

\begin{theorem}[Mordell--Lang]
    \label{Mordell--Lang_bound}
    Let $G, X$ and $x_1, \dots, x_r$ be as in Theorem \ref{Mordell_height_bound}. Let $\Gamma$ denote the group generated by $x_1, \dots, x_r$. If $x \in X^\openlocus(\overline{k}) \cap \Gamma^{\mathrm{div}}$ then there exists a positive integer $N$ with $Nx \in \Gamma$ and
    \begin{align*}
        N \leq c_3\max\left\{1, R^{-1} \left(H^{2r - 1} \max\{1, H\}\right)^{1/2}\right\}
    \end{align*}
    where $c_3$ is an effectively computable constant depending only on $G$ and $X$.
\end{theorem}
\begin{proof}
    Let $x \in X^\circ(\overline{k}) \cap \Gamma^{\textrm{div}}$ with $Nx \in \Gamma$, say $Nx = m_1 x_1 + \dots + m_r x_r$. Let $\vec{u}_1, \dots, \vec{u}_r \in F_G$ denote logarithms of $x_1, \dots, x_r$, respectively. If $\vec{u}$ denotes a logarithm of $x$ then
    \begin{align*}
        \exp_G(N\vec{u}) = N x = \exp_G(m_1 \vec{u}_1 + \dots + m_r \vec{u}_r),
    \end{align*}
    so there exists some $\vec{\lambda} \in \Lambda_G$ with
    \begin{align*}
        \vec{u} = \frac{m_1}{N} \vec{u}_1 + \dots + \frac{m_r}{N} \vec{u}_r + \frac{\vec{\lambda}}{N}.
    \end{align*}
    After choosing a basis $\vec{\lambda}_1, \dots, \vec{\lambda}_{2g + t}$ of $\Lambda_G$, we may define the map
    \begin{align*}
        \phi : \R^r \times \R^{2g + t} &\to \Lie(G) \\
        (\vec{a}, \vec{b}) &\mapsto
        a_1 \vec{u}_1 + \dots + a_r \vec{u}_r +
        b_1 \vec{\lambda}_1 + \dots + b_{2g + t} \vec{\lambda}_{2g + t},
    \end{align*}
    which is definable in $\R_{\mathrm{LN, PF}}$ by Proposition \ref{definability_of_exponential_map}. Then $W = (\exp_G \circ \phi)^{-1}((X^\circ)^\an)$ is an $\R_{\mathrm{LN, PF}}$-definable subset of $\R^r \times \R^{2g + t}$. If $S \subseteq W$ is a semi-algebraic curve, then so is $\phi(S) \subseteq \Lie(G)$. By Lemma 8.1 in Orr's article \cite{o-minimality_and_diophantine_geometry}, there exists an intermediate complex subvariety $\phi(S) \subseteq Y \subseteq \exp_G^{-1}((X^\circ)^\an)$. By Ax--Lindemann--Weierstrass (Theorem \ref{Ax--Lindemann--Weierstrass}), the Zariski closure of $\exp_G(Y)$ is a translate of a algebraic subgroup, which must be contained in $X \setminus X^\circ$. Hence $W$ does not contain a semi-algebraic curve. Applying the effective point counting theorem (Theorem \ref{effective_point_counting}), we obtain
    \begin{align*}
        |W(\Q, M)| \leq c_7(\eps) M^\eps
    \end{align*}
    for an effective constant $c_7$, which depends on $G$, $X$ and the parameter $\eps > 0$, but not on $x_1, \dots, x_r$ since $W$ varies in a definable family over the logarithms $\vec{u}_1, \dots, \vec{u}_r$. On the other hand, each point in the Galois orbit of $x \in X(\overline{k}) \cap \Gamma^{\mathrm{div}}$ produces a unique rational point $\vec{w} = (m_1/N, \dots, m_r/N, b_1/N, \dots, b_{2g + t}/N) \in W$ where $|\vec{b}|_\infty \leq N$. At this stage, either $h_G(x) \leq N^{-1}$ or 
    \begin{align*}
        H(\vec{w}) &\leq \max\left\{N, c_1(X)R^{-1} \left(H^{2r - 1}\max\{1, H\}\right)^{1/2} N^3\right\}
        \\ &\leq 
        N^3 \max\left\{1, c_1(X)R^{-1} \left(H^{2r - 1}\max\{1, H\}\right)^{1/2}\right\}.
    \end{align*}
    Let the right hand side be $c_{12} N^3$. We now take $M = c_{12} N^3$ in the point counting theorem to obtain
    \begin{align*}
        \frac{c_{11} N^2}{\max\{1, \log(c_{10} N^2)\}} \leq
        |W(\Q, c_{12} N^3)|^{1 + 2g} \leq c_7^{1 + 2g} c_{12}^{\eps(1 + 2g)} N^{3\eps(1 + 2g)}.
    \end{align*}
    If $0 < \eps (1 + 2g) < 1$ is chosen so that
    \begin{align*}
        N^{3\eps (1 + 2g)} \leq \frac{c_{11}N}{\max\{1, \log(c_{10} N^2)\}},
    \end{align*}
    then we obtain the sought $N \leq c_7^{1 + 2g} c_{12}$.
\end{proof}

The upper bound on the height given in Theorem \ref{introduction_Mordell--Lang_bound} may be deduced from the upper bound on $N$ in Theorem \ref{Mordell--Lang_bound} as follows. First, we get an upper bound in terms of $N$
\begin{align*}
    N h_G(x) \leq h_G(y) \leq H |\vec{m}|_2^2 \leq
    c_1^2 R^{-2}
    H^{2r} \max\{1, H\}
    N^3,
\end{align*}
and then we use the upper bound on $N$ given in the theorem to obtain
\begin{align*}
    h_G(x) &\leq
    c_1^2R^{-2} H^{2r} \max\{1, H\} \left(
    c_7^{2(1 + 2g)}
    \max\left\{1, c_1 R^{-1} \left(H^{2r - 1}\max\{1, H\}\right)^{1/2}\right\}
    \right)^2
    \\ &\leq
    (c_1^4 c_7^{2(1 + 2g)})
    \max\{1, R^{-2} H^{2r} \max\{1, H\}\}
    \max\{1, R^{-2} H^{2r - 1}\max\{1, H\}\}
    \\ &\leq 
    (c_1^4 c_7^{2(1 + 2g)})
    \max\{1, R^{-2} H^{2r - 1} \max\{1, H\}^2\}^2.
\end{align*}
This concludes the proof of Theorem \ref{introduction_Mordell--Lang_bound}.

\clearpage



\clearpage


\bibliographystyle{alpha}
\bibliography{article/backmatter/references}


\end{document}